\documentclass[a4paper,12pt]{amsart}

\usepackage{amsmath,amssymb,paralist,upgreek,xcolor}
\usepackage[colorlinks=true,linkcolor=magenta,citecolor=cyan,urlcolor=olive]{hyperref}
\usepackage{cleveref}
\usepackage[top=2cm,bottom=2cm,left=3cm,right=3cm]{geometry}

\numberwithin{equation}{section}
\newtheorem{theorem}{Theorem}
\newtheorem{lemma}[theorem]{Lemma}
\newtheorem{corollary}[theorem]{Corollary}
\newtheorem{proposition}[theorem]{Proposition}
\theoremstyle{definition}

\newcommand\avg[2]{\langle #1\rangle_{#2}}
\newcommand\R{\mathbb R}
\newcommand\dd{\mathrm d}
\newcommand\e{\mathrm e}

\title[Riesz transforms, maximal functions and weights]{Riesz transforms, maximal functions and weights for the harmonic oscillator}
\author{Yunxiang Wang, Yufeng Yang and Huohao Zhang}
\address{Yunxiang Wang, Department of Mathematics, Sun Yat-sen University,\newline Guangzhou, 510275, P. R. China}
\email{\href{mailto:wangyx677@mail.sysu.edu.cn}{wangyx677@mail.sysu.edu.cn}}
\address{Yufeng Yang, Department of Mathematics, Sun Yat-sen University,\newline Guangzhou, 510275, P. R. China}
\email{\href{mailto:yangyf57@mail2.sysu.edu.cn}{yangyf57@mail2.sysu.edu.cn}}
\address{Huohao Zhang, School of Mathematics, Sun Yat-sen University,\newline Guangzhou, 510275, P. R. China}
\email{\href{mailto:zhanghh58@mail2.sysu.edu.cn}{zhanghh58@mail2.sysu.edu.cn}}
\hypersetup{pdftitle={Weighted estimates for the Riesz transform and the heat maximal operator of the harmonic oscillator}}

\begin{document}

	\begin{abstract}
				Let $L=-\Delta+|x|^2$ be the harmonic oscillator on $\R^n$, let $1<p<\infty$,
		and let $w$ be locally integrable and positive almost everywhere.
		We show that the Riesz transform $\nabla L^{-1/2}$ is bounded on $L^p(w)$
		if and only if there exist $C>0$ and $0<c<2p$ such that
		for all $x\in\R^n$ and $0<r\leq1$,
		\begin{align*}
            \frac1{|B(x,r)|}\int_{B(x,r)}w(y)\,\dd y
            \left(\frac1{|B(x,r)|}\int_{B(x,r)}w(y)^{-\frac1{p-1}}\,\dd y\right)^{p-1}
            \leq C\e^{cr|x|}.
        \end{align*}
		The same condition characterizes the boundedness of the heat maximal operator
		$f\mapsto\sup_{t>0}\e^{-tL}|f|$ on $L^p(w)$.
		At $c=2p$, the condition is insufficient for either operator.
	\end{abstract}
	\maketitle

	\section{Introduction}

		Let $L=-\Delta+|x|^2$ be the harmonic oscillator on $\R^n$, $n\geq1$.
	We consider the associated Riesz transform
	\begin{align}\label{e1.1}
        Rf:=\nabla L^{-\frac12}f=\frac1{\sqrt{\uppi}}\int_0^\infty\nabla\e^{-sL}f\frac{\dd s}{\sqrt s}
    \end{align}
	and the heat maximal operator
	\begin{align}\label{e1.2}
        H^*f(x):=\sup_{t>0}\e^{-tL}|f|(x).
    \end{align}
	For $f\in L^2$, the integral in \eqref{e1.1} converges strongly in $L^2$ at both endpoints.
	In the weighted estimates below, we initially take $f\in C_c^\infty(\R^n)$.
	Let $1<p<\infty$. For a locally integrable weight $w$ with $0<w<\infty$
	almost everywhere, write
	\begin{align*}
        p':=\frac p{p-1},\qquad\sigma:=w^{1-p'},\qquad\avg fE:=\frac1{|E|}\int_Ef(x)\,\dd x,u(E)=\int_E u(x)\,\dd x.
    \end{align*}
		The last notation applies to any nonnegative measurable function. Here $L^p(w):=L^p(\R^n,w(x)\,\dd x)$ and $|Rf(x)|$ denotes the Euclidean norm of $Rf(x)$.
	We denote by $B(x,r)$ the open ball of radius $r$ centered at $x$.
	We use $\lesssim$ for inequalities up to a multiplicative constant and $\asymp$
	for two-sided estimates. Subscripts indicate the dependence of the implicit constants on the parameters.
    
    For the Laplacian on $\R^n$, each of the three operators
	\begin{align*}
        \nabla(-\Delta)^{-\frac12},\qquad f\mapsto\sup_{t>0}\e^{t\Delta}|f|,\qquad Mf(x)=\sup_{r>0}\avg{|f|}{B(x,r)}
    \end{align*}
	is bounded on $L^p(w)$ if and only if
	\begin{align}\label{eq:Ap}
        [w]_{A_p}=\sup_B\avg wB\avg\sigma B^{p-1}<\infty,
    \end{align}
		where the supremum is taken over all Euclidean balls.
	For the maximal function, see \cite{Muck} or
\cite[Theorem~I, p.~242]{CF}. The weighted estimate for the classical
Riesz transforms then follows from
\cite[Theorem~III and Lemma~3, p.~244]{CF}.
	The heat maximal operator is comparable to $M$ pointwise. Indeed,
	\begin{align*}
        \avg{|f|}{B(x,\sqrt t)}\lesssim\e^{t\Delta}|f|(x)\lesssim\sum_{j\ge0}2^{jn}\e^{-4^{j-2}}\avg{|f|}{B(x,2^j\sqrt t)}\lesssim Mf(x).
    \end{align*}
	For the Riesz transform, the necessity of \eqref{eq:Ap} follows by testing its first component on two balls of radius $r$ whose centers differ by $4re_1$, where $e_1=(1,0,\dots,0)$. We give the argument in Section~\ref{sec:nec}.

		For the harmonic oscillator, Bailey \cite[Theorems~A and~B and Proposition~C]{BaileyMax}
proved the boundedness of $H^*$ for a class of weights strictly larger than $A_p$.
He later obtained a necessary condition for its boundedness
\cite{Bailey}. For Riesz transforms associated with Schr\"odinger
operators, Bailey \cite{Bailey} and Dalmasso, Lezama and Toschi
\cite{DLT} obtained weighted estimates allowing exponential
growth and decay of the weight.

	In this article, we show that $R$ and $H^*$ are bounded on $L^p(w)$ for exactly the same weights $w$, and give a complete characterization of this class. Our main result is as follows.
	\begin{theorem}\label{thm:main}
		Let $1<p<\infty$. The estimates
		\begin{gather}
            \|Rf\|_{L^p(w)}\leq N_R\|f\|_{L^p(w)},\label{eq:riesz}\\
			\|H^*f\|_{L^p(w)}\leq N_H\|f\|_{L^p(w)}\label{eq:max}
        \end{gather}
		with constants independent of $f$ are equivalent. Each holds if and only if there exists $0<c<2p$ such that
		\begin{align}\label{eq:unit}
            \avg w{B(x,r)}\avg\sigma{B(x,r)}^{p-1}\lesssim\e^{cr|x|},\qquad x\in\R^n,\quad0<r\le1.
        \end{align}
	\end{theorem}
        Equivalently, one may require that for some $0<c<2p$,
    \begin{align}\label{eq:balls}
        \avg w{B(x,r)}\avg\sigma{B(x,r)}^{p-1}\lesssim\e^{cr(|x|+r)},\qquad x\in\R^n,\quad r>0.
    \end{align}
    See Lemma~\ref{lem:step} below. We also give two characterizations in terms of the heat semigroup. For $b>0$ let
	\begin{align*}
        L_b:=-\Delta+b^2|x|^2,\qquad H_t^{(b)}:=\e^{-\frac tbL_b}.
    \end{align*}
	Thus $H_t^{(1)}=H_t=\e^{-tL}$. For $t>0$ and nonnegative measurable $f$, we define $H_t^{(b)}f$ by its positive integral kernel, allowing the value $+\infty$. Following \cite{DKP}, we write $w\in A_{p,L_b}$ if
	\begin{align}\label{eq:heat}
        \sup_{t>0}\Big\|\big(H_t^{(b)}w\big)^{\frac1p}\big(H_t^{(b)}\sigma\big)^{\frac1{p'}}\Big\|_\infty<\infty.
    \end{align}
	We further set $\rho(x):=(1+|x|)^{-1}$.
	\begin{corollary}\label{thm:heat}
		Let $1<p<\infty$. Each of the following conditions is equivalent to \eqref{eq:riesz} and to \eqref{eq:max}.
		\begin{asparaenum}[\rm (i)]
			\item\label{thm:heat(i)} For some $0<\theta<1$,
			\begin{align}\label{eq:twoscale}
                \sup_{t>0}\Big\|\big(H_t^{(p\theta)}w\big)^{\frac1p}\big(H_t^{(p'\theta)}\sigma\big)^{\frac1{p'}}\Big\|_\infty<\infty.
            \end{align}
			In particular, for $p=2$ the condition is $w\in A_{2,L_b}$ for some $0<b<2$.
			\item\label{thm:heat(ii)} $w^\beta\in A_{2,L}$ for some $\beta>1/p$ and
			\begin{align}
                \label{eq:loc}\sup_{x\in\R^n,\,0<r\leq\rho(x)}\avg w{B(x,r)}\avg\sigma{B(x,r)}^{p-1}<\infty.
            \end{align}
		\end{asparaenum}
	\end{corollary}
    
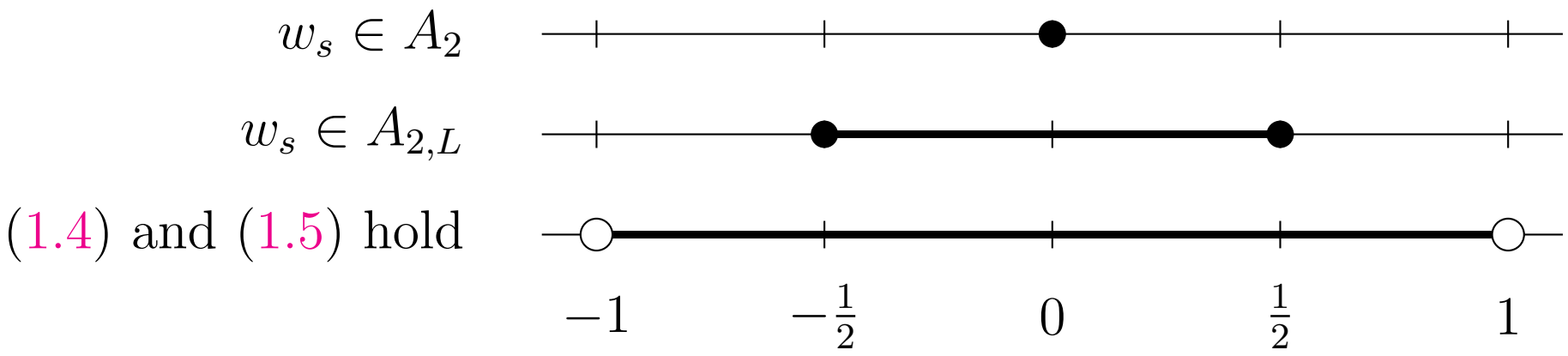
\begin{figure}[ht]
        \centering
        \setlength\unitlength{1pt}
        \begin{picture}(344,89)
            \put(95,70){\makebox(0,0)[r]{$w_s\in A_2$}}
            \put(95,48){\makebox(0,0)[r]{$w_s\in A_{2,L}$}}
            \put(95,26){\makebox(0,0)[r]{\eqref{eq:riesz} and \eqref{eq:max} hold}}
            \put(112,70){\line(1,0){224}}
            \put(112,48){\line(1,0){224}}
            \put(112,26){\line(1,0){224}}
            \multiput(124,67)(50,0){5}{\line(0,1){6}}
            \multiput(124,45)(50,0){5}{\line(0,1){6}}
            \multiput(124,23)(50,0){5}{\line(0,1){6}}
            \linethickness{1.6pt}
            \put(224,70){\circle*6}
            \put(174,48){\line(1,0){100}}
            \put(174,48){\circle*6}\put(274,48){\circle*6}
            \put(127,26){\line(1,0){194}}
            \thinlines
            \put(124,26){\color{white}\circle*7}\put(324,26){\color{white}\circle*7}
            \put(124,26){\circle7}\put(324,26){\circle7}
            \put(124,8){\makebox(0,0){$-1$}}
            \put(174,8){\makebox(0,0){$-\frac12$}}
            \put(224,8){\makebox(0,0){$0$}}
            \put(274,8){\makebox(0,0){$\frac12$}}
            \put(324,8){\makebox(0,0){$1$}}
        \end{picture}
        \caption{Admissible values of $s$ for $w_s(x)=\e^{s|x|^2}$ when $p=2$.}
        \label{fig:intervals}
    \end{figure}

	    Every $A_p$ weight belongs to $A_{p,L}$ by Lemma~\ref{lem:bridge} below.
Taking $b_1=b_2=1$ in \eqref{eq:heatball}, we see that every $w\in A_{p,L}$
satisfies \eqref{eq:balls} with $c=p$. By Theorem~\ref{thm:main}, both
\eqref{eq:riesz} and \eqref{eq:max} therefore hold for such weights.
Neither estimate implies $w\in A_{p,L}$, even for the Gaussian weights
$w_s(x):=\e^{s|x|^2}$. Indeed, Theorem~\ref{thm:main} gives the following result.
	\begin{corollary}\label{cor:gauss}
		Let $1<p<\infty$ and $s\in\R$. Each of $R$ and $H^*$ is bounded on $L^p(w_s)$ if and only if $|s|<p/2$.
	\end{corollary}
	On the other hand, Proposition~\ref{prop:gaussheat} below gives $w_s\in A_{p,L}$ exactly for
    \begin{align*}
        -\frac12\min\{\sqrt{p-1},p-1\}\leq s\leq\frac12\min\{1,\sqrt{p-1}\}.
    \end{align*}
    For comparison, $w_s\in A_p$ if and only if $s=0$
(see Section~\ref{sec:comparison}).
Figure~\ref{fig:intervals} illustrates the three conditions when $p=2$.

    For sufficiency, we show that \eqref{eq:unit} holds if and only if $w$ admits the factorization
    \begin{align*}
        w=v\e^{p\varphi},\qquad v\in A_p,\qquad|\varphi(x)-\varphi(y)|\leq a\,d(x,y)
    \end{align*}
    for some $0<a<1$, where
    \begin{align*}
        d(x,y):=\inf_{\gamma:x\to y}\int_\gamma|z|\,|\dd z|.
    \end{align*}
    This allows us to reduce the proof to the classical weighted estimates by showing that
    \begin{gather*}
        |\e^\varphi R(\e^{-\varphi}f)-Rf|\lesssim_a Mf,\\
        \e^\varphi H^*(\e^{-\varphi}f)\lesssim_a Mf.
    \end{gather*}
	
    For necessity, the main point is to obtain $c<2p$ from either \eqref{eq:riesz} or \eqref{eq:max}. In the variables $y=x+\rho(x)u$, we have
	\begin{align*}
        \rho(x)^2L_y=-\Delta_u+\rho(x)^2|x+\rho(x)u|^2.
    \end{align*}
		As $|x|\to\infty$, the potential converges uniformly to $1$ on compact sets. The heat kernel of $-\Delta+1$ satisfies
	\begin{align*}
        \e^{z_1}(4\uppi t)^{-\frac n2}\e^{-t-\frac{|z|^2}{4t}}=(4\uppi t)^{-\frac n2}\e^{-\frac{|z-2te_1|^2}{4t}},
    \end{align*}
	where $z_1$ is the first component of $z$. We use this identity to compare averages of $\e^{-pu_1}w(x+\rho(x)u)$ on two boxes. At each step we choose a translate in the $e_1$ direction on which this average is at most $\e^{-p}$ times its previous value. Iteration and rotation of the boxes yield the strict inequality $c<2p$.

	Section~\ref{sec:pre} collects the kernel estimates and recasts \eqref{eq:unit} in terms of averages of $\log w$. Sections~\ref{sec:suff} and~\ref{sec:nec} deal with sufficiency and necessity, respectively. We
	finish the proof of Theorem~\ref{thm:main} and prove its corollaries in Section~\ref{sec:proof}. In Section~\ref{sec:comparison} we compare the weights in Theorem~\ref{thm:main} with those in $A_p$ and $A_{p,L}$.

	\section{Preliminaries}\label{sec:pre}

	\subsection{The heat kernel}
	The kernel of $H_t$ is given by Mehler's formula
	\begin{align}\label{eq:mehler}
        h_t(x,y)=\frac{\e^{-Q_t(x,y)}}{(2\uppi\sinh(2t))^{\frac n2}},\qquad Q_t(x,y)=\frac14\left(\frac{|x-y|^2}{\tanh t}+\tanh t\,|x+y|^2\right).
    \end{align}
	Indeed, let $a=1/\cosh(2t)$ and $\tau=\frac12\tanh(2t)$. Completing the square gives
	\begin{align*}
        \int_{\R^n}h_t(x,y)f(y)\,\dd y=a^{\frac n2}\e^{-\tau|x|^2}(\e^{\tau\Delta}f)(ax).
    \end{align*}
	Since $a'=-4a\tau$ and $\tau'=a^2=1-4\tau^2$, the right-hand side solves $\partial_tu=\Delta u-|x|^2u$ and tends to $f$ in $L^2$ as $t\to0^+$ for $f\in C_c^\infty(\R^n)$. This yields \eqref{eq:mehler} by uniqueness. In particular, the kernel of $H_t^{(b)}$ for any $b>0$ is
	\begin{align}\label{eq:scaledheat}
        b^{\frac n2}h_t(\sqrt b\,x,\sqrt b\,y)=\left(\frac b{2\uppi\sinh(2t)}\right)^{\frac n2}\e^{-bQ_t(x,y)}.
    \end{align}

	We determine the values of $s$ for which $w_s$ satisfies \eqref{eq:heat}.

	\begin{proposition}\label{prop:gaussheat}
		Let $1<p<\infty$, $b>0$ and $k=p-1$. Then
		\begin{align*}
            w_s\in A_{p,L_b}\ \Longleftrightarrow\ -\min\{k,\sqrt k\}\leq\frac{2s}b\leq\min\{1,\sqrt k\}.
        \end{align*}
	\end{proposition}

	\begin{proof}
				Put $\alpha=2s/b$ and $u=\tanh(2t)$. In the integral defining $H_t^{(b)}w_s(x)$,
		the coefficient of $|y|^2$ in the exponent is $-b(1-\alpha u)/(2u)$.
		Thus the integral is finite if and only if $\alpha u<1$.
		In this case, completing the square in \eqref{eq:scaledheat} gives
		\begin{align*}
            H_t^{(b)}w_s(x)=\frac{(1-u^2)^{\frac n4}}{(1-\alpha u)^{\frac n2}}\,\e^{\frac b2\frac{\alpha-u}{1-\alpha u}|x|^2}.
        \end{align*}
		Replacing $\alpha$ by $-\alpha/k$ gives the formula for $w_s^{1-p'}$. Thus both integrals are finite for every $t>0$ if and only if $-k\leq\alpha\le1$.

		The coefficient of $|x|^2$ in the logarithm of the product in \eqref{eq:heat} is
		\begin{align*}
            \frac b{2p}\left(\frac{\alpha-u}{1-\alpha u}-\frac{\alpha+ku}{1+\frac{\alpha u}k}\right)=\frac{bu}{2k}\,\frac{\alpha^2-k+(k-1)\alpha u}{(1-\alpha u)(1+\frac{\alpha u}k)}.
        \end{align*}
		Suppose $-k\leq\alpha\leq1$. The denominator is positive throughout $0<u<1$.
		It suffices to check the affine numerator $\alpha^2-k+(k-1)\alpha u$ at the two endpoints in $u$.
		Its values are $\alpha^2-k$ at $u=0$ and $(\alpha-1)(\alpha+k)\leq0$ at $u=1$.
		Thus the coefficient is nonpositive throughout $0<u<1$ precisely when
		$\alpha^2\leq k$. If $\alpha^2>k$, it is positive for all sufficiently small times, making the product unbounded in $x$ for each such $t>0$.
		For $\alpha^2\leq k$ the maximum occurs at $x=0$ and equals
		\begin{align*}
            \frac{(1-u^2)^{\frac n4}}{(1-\alpha u)^{\frac n{2p}}(1+\frac{\alpha u}k)^{\frac n{2p'}}}.
        \end{align*}
		This expression is bounded for $-k<\alpha<1$. Since $\alpha^2\leq k$, the endpoint $\alpha=1$ requires $p\geq2$ and the endpoint $\alpha=-k$ requires $p\leq2$. In either case the expression is comparable to $(1-u)^{n|p-2|/(4p)}$ as $u\to1^-$.
	\end{proof}

	\subsection{Kernel estimates}
	For $x,y\in\R^n$ let
	\begin{align*}
        d(x,y)=\inf_{\gamma:x\to y}\int_\gamma|z|\,|\dd z|,
    \end{align*}
	where the infimum is over piecewise smooth curves. If $r=|x-y|$, then
	\begin{align}\label{eq:metric}
        \frac1{48}r(|x|+r)\leq d(x,y)\leq r(|x|+\frac r2).
    \end{align}
		Assume $r>0$. Along the line segment from $x$ to $y$, each point at distance $s$ from $x$
	has norm at most $|x|+s$. Integrating from $0$ to $r$ gives the upper bound.
	For the lower bound, let $\gamma:[0,\ell]\to\R^n$ be any piecewise smooth curve
	joining $x$ and $y$, parametrized by arc length and oriented so that
	$|\gamma(0)|=\max\{|x|,|y|\}$. Since $\ell\geq r$ and $r\leq2|\gamma(0)|$,
	\begin{align*}
		|\gamma(s)|\geq|\gamma(0)|-s\geq\frac12|\gamma(0)|
		\geq\frac16(|x|+r),\qquad 0\leq s\leq r/4.
	\end{align*}
	Thus $\int_\gamma |z|\,|\dd z|\geq r(|x|+r)/24$, which gives the lower bound in \eqref{eq:metric}.

	We shall use the two bounds
	\begin{align}\label{eq:action}
        Q_t(x,y)\geq\frac{|x-y|^2}{4t},\qquad Q_t(x,y)\geq d(x,y).
    \end{align}
	The first inequality follows from $\tanh t\leq t$.
	To prove the second, consider the curve
	\begin{align*}
        \gamma(s)=\frac{\sinh(2(t-s))x+\sinh(2s)y}{\sinh(2t)},\qquad0\leq s\leq t.
    \end{align*}
	Then $\gamma(0)=x$, $\gamma(t)=y$ and $\gamma''=4\gamma$.
	Evaluating the boundary term and integrating by parts, we obtain
	\begin{align*}
        Q_t(x,y)&=\frac14[\gamma\cdot\gamma']_0^t=\int_0^t\left(\frac14|\gamma'|^2+|\gamma|^2\right)\dd s\\
		&\geq\int_0^t|\gamma|\,|\gamma'|\,\dd s\geq d(x,y).
    \end{align*}

	Writing $Q=Q_t(x,y)$, we have
	\begin{align*}
        |\nabla_{x,y}Q|^2+|\nabla_{x,y}^2Q|\lesssim\frac{1+Q}{\tanh t}.
    \end{align*}
	Hence for $j=1,2$ and $0<\delta<1$,
	\begin{align}
        |\nabla_{x,y}^jh_t(x,y)|&\lesssim\frac{(1+Q)^{\frac j2}\e^{-Q}}{(\sinh(2t))^{\frac n2}(\tanh t)^{\frac j2}}\notag\\
		&\lesssim_\delta t^{-\frac{n+j}2}\e^{-(1-\delta)d(x,y)}\e^{-\frac{\delta|x-y|^2}{8t}}.\label{eq:deriv}
    \end{align}
	Here we used $(1+Q)^{j/2}\lesssim_\delta\e^{\delta Q/2}$, \eqref{eq:action} and $(\sinh(2t))^n(\tanh t)^j\gtrsim t^{n+j}$. For $x\ne y$, we integrate \eqref{eq:deriv} against $\dd t/\sqrt t$ and let $s=|x-y|^2/t$ to obtain
	\begin{align}\label{eq:upper}
        \int_0^\infty|\nabla_{x,y}^jh_t(x,y)|\,\frac{\dd t}{\sqrt t}\lesssim_\delta|x-y|^{1-n-j}\e^{-(1-\delta)d(x,y)}.
    \end{align}

	For $g\in C_c^\infty(\R^n)$, integration by parts gives
	\begin{align*}
        \|L^{\frac12}g\|_2^2=\|\nabla g\|_2^2+\||x|g\|_2^2=n\|g\|_2^2+\sum_{j=1}^n\|(\partial_j+x_j)g\|_2^2.
    \end{align*}
	Since $C_c^\infty(\R^n)$ is dense in $D(L^{\frac12})$ with respect to the graph norm,
both $n\|g\|_2^2\leq\|L^{\frac12}g\|_2^2$ and
$\|\nabla g\|_2\leq\|L^{\frac12}g\|_2$ hold for every $g\in D(L^{\frac12})$. Thus $L\geq n$, and taking $g=L^{-\frac12}f$ gives $\|Rf\|_2\leq\|f\|_2$. For $x\ne y$, the integral kernel of $R$ is given by
	\begin{align}\label{eq:kernel}
        K(x,y)=\frac1{\sqrt{\uppi}}\int_0^\infty\nabla_xh_t(x,y)\,\frac{\dd t}{\sqrt t}.
    \end{align}
	Indeed, for $0<\varepsilon<1$, restricting the integral to $\varepsilon<t<1/\varepsilon$ gives the kernel of $Rm_\varepsilon(L)$, where
	\begin{align*}
        m_\varepsilon(\mu)=\frac1{\sqrt{\uppi}}\int_{\varepsilon\mu}^{\frac\mu\varepsilon}\e^{-s}\frac{\dd s}{\sqrt s}\to1^-\qquad(\mu>0,\ \varepsilon\to0^+).
    \end{align*}
		Thus $Rm_\varepsilon(L)f\to Rf$ in $L^2$ by the spectral theorem.
	For bounded, compactly supported $f$, \eqref{eq:upper} gives pointwise
convergence of the truncated integrals outside $\operatorname{supp}f$
by dominated convergence. Comparing with the $L^2$ limit along a subsequence,
we obtain
\begin{align*}
    Rf(x)=\int_{\R^n}K(x,y)f(y)\,\dd y
    \qquad\text{for almost every }x\notin\operatorname{supp}f.
\end{align*}
Outside $\operatorname{supp}f$, we use this integral as the representative of $Rf$.

	\subsection{Averages of \texorpdfstring{$\log w$}{logw}}\label{sec:averages}

	In \eqref{eq:loc} one may replace $\rho(x)$ by $A\rho(x)$ for any fixed $A>0$. To see this, assume the bound up to radius $\tau\rho(x)$ with $0<\tau<A$. On any such ball $B$, H\"older's inequality gives
	\begin{align}\label{eq:subset}
        \left(\frac{|E|}{|B|}\right)^p\leq\frac{w(E)}{|B|}\avg\sigma B^{p-1}\lesssim\frac{w(E)}{w(B)},\qquad E\subset B.
    \end{align}
	The same holds for $\sigma$ with $p'$ in place of $p$.

	For $|x-y|\leq A\rho(x)$,
	\begin{align}\label{eq:rho}
        (1+A)^{-1}\leq\frac{\rho(y)}{\rho(x)}\le1+A.
    \end{align}
	Cover $B(x,A\rho(x))$ by a bounded number of balls with centers in this ball and radius $\tau\rho(x)/(4+4A)$. Join any two centers by a segment and insert balls of the same radius with consecutive centers at most one radius apart. By \eqref{eq:rho} the assumed bound holds on each ball. Consecutive balls overlap in a fixed fraction of their volume. Applying \eqref{eq:subset} to the intersections shows that the averages of $w$ on the covering balls are comparable, as are those of $\sigma$. Summing gives the bound for $\tau\rho(x)<r\leq A\rho(x)$.

	Assume \eqref{eq:loc} and set
	\begin{align*}
        B_x=B(x,\rho(x)),\qquad m(x)=\frac1p\avg{\log w}{B_x}.
    \end{align*}
		Since $|\log w|\lesssim_p w+\sigma$, the function $\log w$ is locally integrable. We deduce from \eqref{eq:loc} that
	\begin{align}
        \label{eq:jensen}\e^{m(x)}\asymp\avg w{B_x}^{\frac1p},\qquad\e^{-m(x)}\asymp\avg\sigma{B_x}^{\frac1{p'}}.
    \end{align}
	Jensen's inequality bounds each left-hand side by the right-hand side. For the reverse bounds, the two left-hand sides have product one and the two right-hand sides have bounded product. For fixed $A\ge1$ and $\eta>0$ we have more generally
	\begin{align}\label{eq:near}
        \avg wE^{\frac1p}\asymp_{A,\eta}\e^{m(x)}\qquad\text{ if }E\subset B(x,A\rho(x)),\ |E|\geq\eta|B_x|.
    \end{align}
	Apply \eqref{eq:subset} to $E$ and $B_x$ inside $B(x,A\rho(x))$. If $|x-y|\leq A\rho(x)$, then $B_y\subset B(x,(2A+1)\rho(x))$ by \eqref{eq:rho}, with the two critical balls of comparable size. Thus \eqref{eq:near} with $E=B_y$ yields
	\begin{align}\label{eq:bounded}
        |m(y)-m(x)|\lesssim_A1\qquad(|x-y|\leq A\rho(x)).
    \end{align}

	The next lemma shows that it suffices to compare $m(x)$ and $m(y)$
when $|x-y|=h\rho(x)$ for one fixed $h>0$.

	\begin{lemma}\label{lem:step}
		Assume \eqref{eq:loc}. Then \eqref{eq:unit} holds for some $0<c<2p$ if and only if
		there exist $h>0$, $0<a_0<1$ and $R_0>0$ such that
		\begin{align}\label{eq:step}
            m(y)-m(x)\leq a_0h\qquad\text{whenever } |x|\geq R_0 \text{ and } |y-x|=h\rho(x).
        \end{align}
		Moreover, if \eqref{eq:step} holds, then for every $a\in(a_0,1)$
		there exist a weight $v$ and a function $\varphi$ such that
		\begin{align}\label{eq:factor}
            w=v\e^{p\varphi},\qquad v\in A_p,\qquad|\varphi(x)-\varphi(y)|\leq a\,d(x,y).
        \end{align}
		In particular, \eqref{eq:balls} holds with $c=2pa$ for each such $a$.
	\end{lemma}

	\begin{proof}
		Suppose \eqref{eq:unit} holds. Fix $h\ge1$ and let $|x-y|=h\rho(x)$. For $|x|$ sufficiently large, depending on $h$, we have
		\begin{align}\label{eq:mid}
            \begin{gathered}
                B_x\cup B_y\subset B=B(z,r),\quad z=\frac{x+y}2,\quad r=(\frac h2+2)\rho(x),\\
    			\frac12\leq\frac{\rho(y)}{\rho(x)}\le2,\qquad r\le1,\qquad|z|+r\leq|x|+1.
            \end{gathered}
        \end{align}
		By Jensen's inequality and \eqref{eq:unit},
		\begin{align*}
            \e^{m(y)-m(x)}&\leq\avg w{B_y}^{\frac1p}\avg\sigma{B_x}^{\frac1{p'}}\\
			&\lesssim h^n\avg wB^{\frac1p}\avg\sigma B^{\frac1{p'}}\lesssim h^n\e^{\frac{ch}{2p}}.
        \end{align*}
		Thus
		\begin{align*}
            \frac{m(y)-m(x)}h\leq\frac c{2p}+\frac{n\log h+C}h.
        \end{align*}
		Since $c<2p$, fixing $h$ sufficiently large gives \eqref{eq:step}.

		Conversely, assume \eqref{eq:step} and fix $a_0<a<1$. Increase $R_0$ so that
		\begin{align*}
            (|z|-h\rho(z))\rho(z)\geq\frac{a_0}a,\qquad|z|\geq R_0.
        \end{align*}
		Let $\gamma$ be a curve from $x$ to $y$ outside $B(0,R_0)$. Starting at $z=x$, follow $\gamma$ to the first point $z'$ with $|z'-z|=h\rho(z)$. If such a point exists, then on this arc
		\begin{align*}
            m(z')-m(z)\leq a_0h\leq a(|z|-h\rho(z))h\rho(z)\leq a\int_{\gamma[z,z']}|\xi|\,|\dd\xi|.
        \end{align*}
		Repeat from $z'$. Each complete arc contributes at least $a_0h/a$ to the integral, so there are only finitely many. When no such point remains, $|z-y|<h\rho(z)$, and \eqref{eq:bounded} gives $|m(y)-m(z)|\lesssim_h1$. If $\gamma$ meets $\overline{B(0,R_0)}$, apply the same argument before the first visit and after the last. Between these visits the change in $m$ is bounded by $2\sup_{|z|\leq R_0}|m(z)-m(0)|<\infty$ by \eqref{eq:bounded}. Taking the infimum over curves and then interchanging $x,y$ gives
		\begin{align*}
            |m(y)-m(x)|\leq a\,d(x,y)+C.
        \end{align*}
		Consequently,
		\begin{align*}
            \varphi(x)=\inf_y\{m(y)+a\,d(x,y)\}
        \end{align*}
		satisfies $m-C\leq\varphi\leq m$ and $|\varphi(x)-\varphi(y)|\leq a\,d(x,y)$ by the triangle inequality.

		Set $v=w\e^{-p\varphi}$. By \eqref{eq:metric}, $|\varphi(z)-m(x)|\lesssim1$ for $z\in B_x$. Thus $v$ satisfies \eqref{eq:loc} in place of $w$, and \eqref{eq:jensen} gives
		\begin{align*}
            \avg v{B_x}+\avg{v^{1-p'}}{B_x}\lesssim1.
        \end{align*}
		Consider now $B=B(x,r)$ with $r>\rho(x)$. For $y\in B$ we have $\rho(y)\leq\rho(x)+r<2r$. By the covering lemma we can select disjoint balls $\frac15B_{y_j}$ with $y_j\in B$ so that $B\subset\bigcup_jB_{y_j}$. As $\frac15B_{y_j}\subset2B$, disjointness gives
		\begin{align*}
            \int_B(v+v^{1-p'})\lesssim\sum_j|B_{y_j}|\lesssim|B|.
        \end{align*}
		Together with the local estimate this proves $v\in A_p$.

		Finally, on any ball $B=B(x,r)$ we may join two points by a segment in $B$ to obtain
		\begin{align*}
            \avg wB\avg\sigma B^{p-1}\leq[v]_{A_p}\e^{p\sup_{y,z\in B}|\varphi(y)-\varphi(z)|}\leq[v]_{A_p}\e^{2par(|x|+r)}.
        \end{align*}
		This implies \eqref{eq:balls} and hence \eqref{eq:unit}.
	\end{proof}

	\subsection{Two classical weighted estimates}

		We include a proof of the weighted estimates used below. The selection of
	dyadic subcubes follows the proof of \cite[Theorem~3.1]{Lerner}.

	\begin{lemma}\label{lem:cz}
		Let $T$ be a linear operator bounded on $L^2(\R^n)$ with kernel $K_T$ off the diagonal satisfying
		\begin{align*}
            |K_T(x,y)|+|x-y||\nabla_{x,y}K_T(x,y)|\lesssim|x-y|^{-n}.
        \end{align*}
		If $1<p<\infty$ and $v\in A_p$, then
		\begin{align*}
            \|Tf\|_{L^p(v)}+\|Mf\|_{L^p(v)}\lesssim\|f\|_{L^p(v)}.
        \end{align*}
	\end{lemma}

	\begin{proof}
		By density, it suffices to consider bounded, compactly supported $f$.
		Put $Sf=|Tf|+Mf$ and fix $A=8\sqrt n$. We first prove the weak type $(1,1)$ estimate
		\begin{align}\label{eq:weak}
            |\{Sf>\alpha\}|\lesssim\alpha^{-1}\|f\|_1,\qquad\alpha>0.
        \end{align}
		The weak type estimate for $M$ follows from the covering lemma.
		To estimate $Tf$, take the maximal dyadic cubes $Q$ with $\avg{|f|}Q>\alpha$ and write
		\begin{align*}
            b_Q=(f-\avg fQ)\mathbf1_Q,\qquad g=f-\sum_Qb_Q.
        \end{align*}
		By maximality and differentiation,
		\begin{align*}
            \sum_Q|Q|\leq\alpha^{-1}\|f\|_1,\quad\|g\|_\infty\le2^n\alpha,\quad\|g\|_1+\sum_Q\|b_Q\|_1\le3\|f\|_1.
        \end{align*}
		Thus $\|Tg\|_2^2\lesssim\alpha\|f\|_1$. If $c_Q$ and $\ell(Q)$ are the center and side length of $Q$, then $\int b_Q=0$ gives
		\begin{align*}
            \int_{(AQ)^c}|Tb_Q(x)|\,\dd x\lesssim\|b_Q\|_1\int_{(AQ)^c}\frac{\ell(Q)}{|x-c_Q|^{n+1}}\,\dd x\lesssim\|b_Q\|_1.
        \end{align*}
		Set $\Omega=\bigcup_Q AQ$. Then $|\Omega|\lesssim\alpha^{-1}\|f\|_1$
and summing the preceding estimates gives
$\int_{\Omega^c}|T(f-g)|\lesssim\|f\|_1$.
Chebyshev's inequality for $Tg$ and $T(f-g)\mathbf1_{\Omega^c}$, together with the weak
type estimate for $M$, gives \eqref{eq:weak}.

		Fix a cube $Q$ and put $F=f\mathbf1_{AQ}$ and $b=\avg{|f|}{AQ}$. The case $b=0$ is immediate. By \eqref{eq:weak} we can choose $C$ so that
		\begin{align*}
            E=\{x\in Q:SF(x)>Cb\},\qquad|E|\le2^{-n-2}|Q|.
        \end{align*}
		Choose maximal dyadic subcubes $P$ of $Q$ with $|P\cap E|>2^{-n-1}|P|$. Almost all of $E$ is covered. We need both inequalities
		\begin{align*}
            \sum_P|P|\leq\frac{|Q|}2,\qquad|P\cap E|\leq\frac{|P|}2
        \end{align*}
		which follow from the size of $E$ and maximality. As $AP\subset AQ$,
		\begin{align*}
            \avg{|f|}{AP}=\avg{|F|}{AP}\lesssim\inf_{P\setminus E}MF\lesssim b.
        \end{align*}
		Thus \eqref{eq:weak} gives $|\{S(f\mathbf1_{AP})>C'b\}|<|P|/2$ for $C'$ large enough. Choose $x_P\in P\setminus E$ with $S(f\mathbf1_{AP})(x_P)\leq C'b$. For $x\in P$, the kernel bound gives
		\begin{align*}
            |T(F\mathbf1_{(AP)^c})(x)|&\leq|TF(x_P)|+|T(f\mathbf1_{AP})(x_P)|\\
			&\quad+C\sum_{j\ge0}2^{-j}\avg{|F|}{2^{j+1}AP}\lesssim b+MF(x_P)\lesssim b.
        \end{align*}
		Here the kernel difference is integrated over the annuli
		$2^{j+1}AP\setminus2^jAP$. For $x\in P$, a ball $B(x,r)$ meeting
		$(AP)^c$ has radius $r\geq(A-1)\ell(P)/2\geq |x-x_P|$. Thus
		$B(x,r)\subset B(x_P,2r)$ and $M(F\mathbf1_{(AP)^c})(x)\lesssim MF(x_P)$.
		On $Q\setminus\bigcup_P P$ we have $SF\leq Cb$ almost
		everywhere. Sublinearity of $S$ therefore yields
		\begin{align*}
            S(f\mathbf1_{AQ})\mathbf1_Q\leq C\avg{|f|}{AQ}\mathbf1_Q+\sum_PS(f\mathbf1_{AP})\mathbf1_P.
        \end{align*}
		Iterate on $Q_0$ and its selected descendants. The family $\mathcal S$
		so obtained includes $Q_0$. At each selection the measure drops by at least
		half, so the union of cubes in generation $j$ has measure at most
		$2^{-j}|Q_0|$. These unions decrease to a null set. At almost
		every $x\in Q_0$ only finitely many steps contribute, and we obtain
		\begin{align}\label{eq:cubes}
            S(f\mathbf1_{AQ_0})\mathbf1_{Q_0}\leq C\sum_{Q\in\mathcal S}\avg{|f|}{AQ}\mathbf1_Q.
        \end{align}
		From each $Q\in\mathcal S$ remove its selected children. The sets
		$G_Q\subset Q$ left over are disjoint and satisfy $|G_Q|\geq|Q|/2$.

				Put $\nu=v^{1-p'}$. By comparison with circumscribed balls,
		\eqref{eq:Ap} and \eqref{eq:subset} also hold for cubes.
		Applying \eqref{eq:subset} to $Q\subset 2Q$ for $v$ and $\nu$ shows that both weights are doubling.
		For either weight $\mu\in\{v,\nu\}$, define
		\begin{align*}
            M_\mu h(x)=\sup_{Q\ni x}\frac1{\mu(Q)}\int_Q|h(y)|\mu(y)\,\dd y,
        \end{align*}
        where $Q$ runs over cubes with sides parallel to the axes.
By the covering lemma and the doubling property of $\mu$, we have
		\begin{align*}
            \mu(\{M_\mu h>\alpha\})\lesssim\alpha^{-1}\int|h|\mu.
        \end{align*}
		Fix $1<q<\infty$. Since $M_\mu(h\mathbf1_{\{|h|\leq\alpha/2\}})\leq\alpha/2$,
		the weak type estimate at level $\alpha/2$ gives
		\begin{align*}
			\mu(\{M_\mu h>\alpha\})\lesssim
			\alpha^{-1}\int_{\{|h|>\alpha/2\}}|h|\mu\,\dd x.
		\end{align*}
		Multiplying by $q\alpha^{q-1}$ and integrating over $\alpha>0$, we obtain by Tonelli's theorem
		\begin{align*}
			\|M_\mu h\|_{L^q(\mu)}^q
			\lesssim q\int_{\R^n}|h|\left(\int_0^{2|h|}\alpha^{q-2}\,\dd\alpha\right)\mu\,\dd x
			\lesssim_q\|h\|_{L^q(\mu)}^q.
		\end{align*}

		For $Q\in\mathcal S$, \eqref{eq:Ap} and \eqref{eq:subset} give
		\begin{align*}
            \frac{\nu(AQ)v(AQ)}{|AQ|}\lesssim\nu(AQ)^{\frac1p}v(AQ)^{\frac1{p'}}\lesssim\nu(G_Q)^{\frac1p}v(G_Q)^{\frac1{p'}}.
        \end{align*}
		For $x\in G_Q$ and bounded, compactly supported $g\ge0$,
		\begin{align*}
            \avg{|f|}{AQ}\leq\frac{\nu(AQ)}{|AQ|}M_\nu\left(\frac f\nu\right)(x),\qquad\avg g{AQ}\leq\frac{v(AQ)}{|AQ|}M_v\left(\frac gv\right)(x).
        \end{align*}
		Take $Q_0$ containing the supports of $f$ and $g$. By \eqref{eq:cubes}, H\"older's inequality and the disjointness of the $G_Q$,
		\begin{align*}
            \int_{\R^n}(Sf)g&\lesssim\sum_{Q\in\mathcal S}|AQ|\avg{|f|}{AQ}\avg g{AQ}\\
			&\lesssim\sum_{Q\in\mathcal S}\left(\int_{G_Q}M_\nu\left(\frac f\nu\right)^p\,\nu\right)^{\frac1p}\left(\int_{G_Q}M_v\left(\frac gv\right)^{p'}\,v\right)^{\frac1{p'}}\\
			&\lesssim\left\|\frac f\nu\right\|_{L^p(\nu)}\left\|\frac gv\right\|_{L^{p'}(v)}=\|f\|_{L^p(v)}\|g\|_{L^{p'}(\nu)}.
        \end{align*}
		Duality completes the proof.
	\end{proof}

	In particular, the lemma applies to each component of $R$ by \eqref{eq:upper} and \eqref{eq:kernel}. It also applies to the classical Riesz transforms, whose Fourier multipliers and kernels are $i\xi_j/|\xi|$ and $-c'_nx_j/|x|^{n+1}$, respectively.

	\section{Sufficient conditions}\label{sec:suff}

		We first derive \eqref{eq:riesz} and \eqref{eq:max} from \eqref{eq:unit}.

	\begin{theorem}\label{thm:suff}
		Let $1<p<\infty$. If \eqref{eq:unit} holds for some $0<c<2p$, then
		\begin{align*}
            \|Rf\|_{L^p(w)}+\|H^*f\|_{L^p(w)}\lesssim\|f\|_{L^p(w)}.
        \end{align*}
	\end{theorem}

	\begin{proof}
		Let $f$ be bounded and compactly supported. Since $r|x|\le1$ for $r\leq\rho(x)$, \eqref{eq:unit} implies \eqref{eq:loc}. Write $w=v\e^{p\varphi}$ as in Lemma~\ref{lem:step} and let $g=\e^\varphi f$. By \eqref{eq:action},
		\begin{align*}
            \e^{\varphi(x)-\varphi(y)}h_t(x,y)\leq(4\uppi t)^{-\frac n2}\e^{-\frac{(1-a)|x-y|^2}{4t}}.
        \end{align*}
		Integrating over $B(x,\sqrt t)$ and the annuli $2^{j-1}\sqrt t<|x-y|\le2^j\sqrt t$, $j\ge1$, gives
		\begin{align}\label{eq:maxpoint}
            \e^\varphi H^*(\e^{-\varphi}g)\lesssim_aMg.
        \end{align}

		For the Riesz transform $R$, we claim that
		\begin{align}\label{eq:conjugate}
            |\e^\varphi R(\e^{-\varphi}g)-Rg|\lesssim_aMg.
        \end{align}
		Indeed, take $\delta=(1-a)/2$ in \eqref{eq:upper}. Since $|\e^u-1|\leq|u|\e^{|u|}$, we have
		\begin{align*}
            |\e^{\varphi(x)-\varphi(y)}-1|\int_0^\infty|\nabla_xh_t(x,y)|\,\frac{\dd t}{\sqrt t}\lesssim_a\frac{d(x,y)\e^{-\delta d(x,y)}}{|x-y|^n}.
        \end{align*}
		On $2^{k-1}<|x-y|\le2^k$, \eqref{eq:metric} gives $d(x,y)\asymp s_k=2^k(|x|+2^k)$. Hence
		\begin{align*}
            \int_{\R^n}\frac{d(x,y)\e^{-\delta d(x,y)}}{|x-y|^n}|g(y)|\,\dd y&\lesssim\sum_{k\in\mathbb Z}s_k\e^{-c_\delta s_k}\avg{|g|}{B(x,2^k)}\\
			&\lesssim_aMg(x),
        \end{align*}
				since $s_{k+1}\geq2s_k$. Let $R_\varepsilon=Rm_\varepsilon(L)$ and denote its kernel by $K_\varepsilon$.
		Since
		\begin{align*}
			\e^{\varphi(x)}R_\varepsilon f(x)-R_\varepsilon g(x)
			=\int_{\R^n}(\e^{\varphi(x)-\varphi(y)}-1)K_\varepsilon(x,y)g(y)\,\dd y,
		\end{align*}
		the preceding estimates give \eqref{eq:conjugate} for $R_\varepsilon$ uniformly in $\varepsilon$.
		Since $\varphi$ is locally bounded, both $f$ and $g$ belong to $L^2$.
		By the $L^2$ convergence established after \eqref{eq:kernel}, we can choose
		a single sequence $\varepsilon_j\to0^+$ along which
		$R_{\varepsilon_j}f\to Rf$ and $R_{\varepsilon_j}g\to Rg$ almost everywhere.
		Passing to the limit along this sequence gives \eqref{eq:conjugate}.

		Combining \eqref{eq:maxpoint} and \eqref{eq:conjugate} with Lemma~\ref{lem:cz}, we obtain
		\begin{align*}
            \|Rf\|_{L^p(w)}+\|H^*f\|_{L^p(w)}&\leq\|Rg\|_{L^p(v)}+C_a\|Mg\|_{L^p(v)}\\
			&\lesssim\|g\|_{L^p(v)}=\|f\|_{L^p(w)}.
        \end{align*}
		The estimate for $R$ extends by density. For $H^*$ apply monotone convergence to $\min\{|f|,j\}\mathbf1_{B(0,j)}$.
	\end{proof}

		To prove Corollary~\ref{thm:heat}, we need estimates for the heat semigroups
	associated with two possibly different parameters $b_1$ and $b_2$.

	\begin{lemma}\label{lem:bridge}
		Let $b_1,b_2>0$. If \eqref{eq:factor} holds with $b_1>pa$ and $b_2>p'a$, then
		\begin{align}\label{eq:pair}
            \sup_{t>0}\big\|(H_t^{(b_1)}w)^{\frac1p}(H_t^{(b_2)}\sigma)^{\frac1{p'}}\big\|_\infty<\infty.
        \end{align}
		In turn, \eqref{eq:pair} implies that for every $B=B(x,r)$,
		\begin{align}\label{eq:heatball}
            \avg wB^{\frac1p}\avg\sigma B^{\frac1{p'}}\lesssim\e^{\left(\frac{b_1}p+\frac{b_2}{p'}\right)r(|x|+r)}.
        \end{align}
	\end{lemma}

	\begin{proof}
		By \eqref{eq:action} and \eqref{eq:scaledheat}, for $b>|\alpha|a$,
		\begin{align*}
            b^{\frac n2}h_t(\sqrt b\,x,\sqrt b\,y)\e^{\alpha(\varphi(y)-\varphi(x))}\leq\left(\frac b{4\uppi t}\right)^{\frac n2}\e^{-\frac{(b-|\alpha|a)|x-y|^2}{4t}}.
        \end{align*}
		Use $(b,\alpha)=(b_1,p)$ for the first integral and $(b_2,-p')$ for the second. Set $B_j=B(x,2^j\sqrt t)$. Recalling that $\sigma=v^{1-p'}\e^{-p'\varphi}$, we split each integral over $B_0$ and the annuli $B_j\setminus B_{j-1}$, $j\ge1$. This gives
		\begin{gather*}
            \e^{-p\varphi(x)}H_t^{(b_1)}w(x)\lesssim\sum_{j\ge0}2^{nj}\e^{-\epsilon4^j}\avg v{B_j},\\
			\e^{p'\varphi(x)}H_t^{(b_2)}\sigma(x)\lesssim\sum_{j\ge0}2^{nj}\e^{-\epsilon4^j}\avg{v^{1-p'}}{B_j}
        \end{gather*}
		for some $\epsilon>0$. Raise the first inequality to the power $1/p$ and the second to $1/p'$. The factors involving $\varphi(x)$ cancel in the product. To estimate a pair of averages, use $B_j,B_k\subset B_{\max\{j,k\}}$ to obtain
		\begin{align*}
            \avg v{B_j}^{\frac1p}\avg{v^{1-p'}}{B_k}^{\frac1{p'}}\leq2^{n|j-k|}[v]_{A_p}^{\frac1p}.
        \end{align*}
		By subadditivity we may take the two powers inside the sums for an upper bound. The exponential decay makes the resulting double series in $j,k$ convergent, proving \eqref{eq:pair}.

		To prove \eqref{eq:heatball}, fix $B(x,r)$ and choose $t$ so that
		\begin{align*}
            q=\tanh t=\frac{r^2}{1+2r(|x|+r)}<\frac12.
        \end{align*}
		For $y\in B(x,r)$,
		\begin{gather*}
            Q_t(x,y)\leq\frac14\left(\frac{r^2}q+q(2|x|+r)^2\right)\leq\frac14+r(|x|+r),\\
			\sinh(2t)=\frac{2q}{1-q^2}\lesssim r^2.
        \end{gather*}
		It follows from \eqref{eq:scaledheat} that
		\begin{align*}
            b^{\frac n2}h_t(\sqrt b\,x,\sqrt b\,y)\gtrsim_br^{-n}\e^{-br(|x|+r)},\qquad y\in B(x,r).
        \end{align*}
				To use \eqref{eq:pair} at a given $x$, take bounded, compactly supported
		truncations of $w$ and $\sigma$ increasing to the respective weights.
		By positivity, the truncated product is bounded almost everywhere by the
		constant in \eqref{eq:pair}, hence everywhere by continuity.
		Apply the kernel lower bound in both integrals and then use
		monotone convergence to obtain \eqref{eq:heatball}.
	\end{proof}

	\section{Necessary conditions}\label{sec:nec}

	We derive \eqref{eq:balls} from either \eqref{eq:riesz} or \eqref{eq:max},
with a lower bound for $2p-c$ in terms of the corresponding constant.

	\begin{theorem}\label{thm:nec}
		Let $1<p<\infty$. Then
		\begin{gather*}
            \eqref{eq:riesz}\ \Longrightarrow\ \eqref{eq:balls}\quad\text{with}\quad c=2p\left(1-\frac{\delta_n}{1+N_R^2}\right),\\
			\eqref{eq:max}\ \Longrightarrow\ \eqref{eq:balls}\quad\text{with}\quad c=2p\left(1-\frac{\delta_{n,p}}{1+N_H^{2p}}\right),
        \end{gather*}
		where $0<\delta_n,\delta_{n,p}<1$ depend only on the indicated parameters.
	\end{theorem}

		Suppose that either \eqref{eq:riesz} or \eqref{eq:max} holds on $C_c^\infty(\R^n)$.
	The same estimate holds with the same constant for every bounded, compactly
	supported function $f$. Indeed, choose an open ball $B$ containing the support
	of $f$ and set $r=\max\{2,p\}$. By density, choose $f_j\in C_c^\infty(B)$
	converging to $f$ in $L^r(B,(1+w)\,\dd x)$. Since $|B|+w(B)<\infty$,
	H\"older's inequality gives convergence in both $L^2(\R^n)$ and $L^p(w)$.
	The $L^2$-boundedness of $R$ gives $Rf_{j_k}\to Rf$ almost everywhere
	along a subsequence. Since $h_t(x,\cdot)\in L^2(\R^n)$ for every $x\in\R^n$
	and $t>0$, Cauchy--Schwarz gives $H_t|f_j|(x)\to H_t|f|(x)$.
	Each such limit is bounded by the lower limit of the maximal functions, so $H^*f\leq\liminf_j H^*f_j$. Fatou's lemma for $w\,\dd x$
	now gives the estimate in both cases.

To treat the two estimates simultaneously, set $Tf=|Rf|$ and $N=N_R$ in the case of \eqref{eq:riesz}, and $Tf=H^*f$ and $N=N_H$ in the case of \eqref{eq:max}. For $X(u)=x+\lambda Uu$, where $\lambda>0$ and $U$ is orthogonal, put
	\begin{align*}
        T_Xf(u)=T(f\circ X^{-1})(X(u)),\qquad W=w\circ X.
    \end{align*}
	By a change of variables,
	\begin{align}\label{eq:scaled}
        \|T_Xf\|_{L^p(W)}\leq N\|f\|_{L^p(W)}.
    \end{align}
For the heat semigroup, we also rescale time by setting $t=\lambda^2 s$. Then
	\begin{align*}
        H_{\lambda^2s}(f\circ X^{-1})(X(u))=\int_{\R^n}\lambda^nh_{\lambda^2s}(X(u),X(v))f(v)\,\dd v.
    \end{align*}
	We first consider two limits of the kernels in these coordinates.

	\begin{lemma}\label{lem:limit}
		Let $\lambda\to0$ and $\lambda|x|\to q$, where $q=0$ or $1$. For $z=u-v$ we have
		\begin{gather}
            \lambda^nh_{\lambda^2s}(X(u),X(v))\ \longrightarrow\ k_{q,s}(z)=(4\uppi s)^{-\frac n2}\e^{-q^2s-\frac{|z|^2}{4s}},\label{eq:limit}\\
			\lambda^nU^{\mathsf T}K(X(u),X(v))\ \longrightarrow\ -c_nz\int_0^\infty s^{-\frac{n+3}2}\e^{-q^2s-\frac{|z|^2}{4s}}\,\dd s,\label{eq:Rlimit}
        \end{gather}
		where $c_n>0$. The convergence in \eqref{eq:limit} is locally uniform in $(s,u,v)$ for $s>0$, and that in \eqref{eq:Rlimit} is locally uniform in $(u,v)$ for $u\ne v$. Both limits hold uniformly in $U$.
	\end{lemma}

	\begin{proof}
		By \eqref{eq:mehler},
		\begin{align*}
            4Q_{\lambda^2s}(X(u),X(v))&=\frac{\lambda^2|z|^2}{\tanh(\lambda^2s)}+\tanh(\lambda^2s)|2x+\lambda U(u+v)|^2\\
			&\to\frac{|z|^2}s+4q^2s.
        \end{align*}
		This proves \eqref{eq:limit}. Differentiating the expression for $Q_{\lambda^2s}(X(u),X(v))$ with respect to $u$ gives $2\nabla_u Q_{\lambda^2s}(X(u),X(v))\to z/s$ in the limit. Thus the convergence in \eqref{eq:limit} persists, with the same uniformity, on applying $\nabla_u$. Now $\nabla_u(f\circ X)=\lambda U^{\mathsf T}(\nabla f)\circ X$, so setting $t=\lambda^2s$ in \eqref{eq:kernel} gives
		\begin{align*}
            \lambda^nU^{\mathsf T}K(X(u),X(v))=\frac1{\sqrt{\uppi}}\int_0^\infty\nabla_u\big[\lambda^nh_{\lambda^2s}(X(u),X(v))\big]\frac{\dd s}{\sqrt s}.
        \end{align*}
				Fix a compact set of pairs $(u,v)$ with $u\ne v$ and choose $\eta>0$ so that
		$|z|\geq\eta$ on this set. By \eqref{eq:deriv}, the norm of the integrand is bounded by
		\begin{align*}
			Cs^{-\frac{n+2}2}\e^{-\frac{|z|^2}{16s}}
			\leq Cs^{-\frac{n+2}2}\e^{-\frac{\eta^2}{16s}}.
		\end{align*}
		The right-hand side is integrable on $(0,\infty)$. For each $s>0$, the integrand
		converges uniformly on the chosen compact set and uniformly in $U$.
		Dominated convergence now gives \eqref{eq:Rlimit} with the stated uniformity.
	\end{proof}

	We use the case $q=0$ to verify \eqref{eq:loc}. Let $B=B(x,r)$, $r\leq\tau\rho(x)$, and put
	\begin{align*}
        B'=\begin{cases}B(x+4re_1,r),&Tf=|Rf|,\\
    		B,&Tf=H^*f.
        \end{cases}
    \end{align*}
		For $\tau>0$ sufficiently small and every bounded $f\geq0$
supported in $\overline{B}$, we have
	\begin{align}\label{eq:smalltest}
        Tf\gtrsim\avg fB\quad\text{on }B'.
    \end{align}
	Indeed, take $X(u)=x+ru$. Since $r(1+|x|)\leq\tau$, both $r$ and $r|x|$ tend to zero as $\tau\to0^+$.
	For $H^*$, \eqref{eq:smalltest} follows from \eqref{eq:limit} with $s=1$,
	since $\inf_{|z|\le2}k_{0,1}(z)>0$. For $R$, the limit in \eqref{eq:Rlimit} is $-c'_nz/|z|^{n+1}$. For $u\in B(4e_1,1)$ and $v\in B(0,1)$ we have $z_1\ge2$ and $|z|\le6$, so the first component is negative and bounded away from zero. Uniform convergence preserves both properties for the rescaled kernel when $\tau$ is sufficiently small. This proves \eqref{eq:smalltest}. The limiting kernel changes sign when the balls are interchanged, so the same argument gives \eqref{eq:smalltest} with $B$ and $B'$ interchanged.

		Taking $f_j=\min\{\sigma,j\}\mathbf1_B$ in \eqref{eq:smalltest}
	and using $f_j^pw\leq f_j$, we obtain from the assumed weighted estimate
	\begin{align*}
        w(B')^{\frac1p}\avg{f_j}B\lesssim N\left(\int_B f_j\right)^{\frac1p}.
    \end{align*}
	Divide by $(\int_B f_j)^{1/p}$, noting that $|B|=|B'|$.
	Let $j\to\infty$ and apply monotone convergence to get
	\begin{align*}
        \avg w{B'}^{\frac1p}\avg\sigma B^{\frac1{p'}}\lesssim N.
    \end{align*}
	Thus $\sigma\in L^1_{\mathrm{loc}}$. For $B'=B$ we already have the $A_p$ estimate on $B$. Otherwise multiply by the estimate with $B$ and $B'$ interchanged and use H\"older's inequality on $B'$ to get

$$
\avg wB^{\frac1p}
\avg\sigma B^{\frac1{p'}}
\lesssim N^2.
$$
The results in Section \ref{sec:averages} now yield \eqref{eq:loc}. The same argument also proves the necessity of \eqref{eq:Ap} in the Euclidean estimates of Section 1. Indeed, for the classical Riesz transform the kernel is exactly $-c'_nz/|z|^{n+1}$, so \eqref{eq:smalltest} holds for every $r>0$. For $M$, it follows immediately from the fact that $B(x,r)\subset B(y,2r)$ for every $y\in B(x,r)$.

	It remains to prove \eqref{eq:step}. We shall use the following estimate, in which the size of the boxes is fixed before $h$ is chosen.

	\begin{proposition}\label{prop:step}
		Suppose \eqref{eq:scaled} holds for every $X$. There is an integer $D\ge4$ satisfying
		\begin{align*}
            D^2\lesssim_n1+N_R^2\quad\text{for }R,\qquad D^2\lesssim_{n,p}1+N_H^{2p}\quad\text{for }H^*,
        \end{align*}
		such that for every $h\ge1$ and all sufficiently large $|x|$,
		\begin{align}\label{eq:improvement}
            m(y)-m(x)\leq\left(1-\frac1{3D^2}\right)h+C_D,\qquad|y-x|=h\rho(x).
        \end{align}
		Here $C_D$ may depend on $n,p,D$ and the bound in \eqref{eq:loc}, but is independent of $h,x,y$.
	\end{proposition}

	Let $D\ge4$ be an integer. Put $Q=[0,D]^{n-1}$, $E=I\times Q$, $F=J\times Q$, and choose $I,J$ as follows. For $n=1$ omit the transverse variables and set $|Q|=1$.
	\begin{align*}
        \renewcommand\arraystretch{1.25}
        \begin{array}{c|c|c|c}Tf&I&J&D^{-n}|E|^{\frac1{p'}}|F|^{\frac1p}\\
    		\hline|Rf|&[0,D^2]&[3D^2,4D^2]&D\\
    		H^*f&[0,D]&[D^2,2D^2]&D^{\frac1p}
        \end{array}
    \end{align*}
	For $t\ge0$ write $E_t=te_1+E$ and $F_t=te_1+F$.

	\begin{lemma}\label{lem:box}
		Let $\lambda=\rho(x)$ and $X(u)=x+\lambda Uu$. For every $D\ge4$ and $h\ge1$, there exists $R_{D,h}$ such that if $|x|\geq R_{D,h}$ and $0\leq t\leq h$, then
		\begin{align}\label{eq:box}
            T_Xf(u)\geq\kappa_nD^{-n}\e^{-u_1}\int_{E_t}\e^{v_1}f(v)\,\dd v,\qquad u\in F_t,
        \end{align}
		for every bounded $f\ge0$ supported in $E_t$. The constant $\kappa_n>0$ depends only on $n$.
	\end{lemma}

	\begin{proof}
				Since $\lambda\to0$ and $\lambda|x|\to1$ as $|x|\to\infty$,
		we first establish the desired lower bounds for the limiting kernels in Lemma~\ref{lem:limit} with $q=1$. Let $z=(z_1,z')=u-v$ with $u\in F_t$ and $v\in E_t$. Then $|z'|\leq\sqrt{n-1}\,D$ and
		\begin{align}\label{eq:drift}
            \e^{z_1}k_{1,s}(z)=(4\uppi s)^{-\frac n2}\e^{-\frac{(z_1-2s)^2+|z'|^2}{4s}}.
        \end{align}

		For $H^*$, fix $u\in F_t$ and choose $s=(u_1-t)/2$. This choice is independent of $v$. We have
		\begin{align*}
            \frac{D^2}2\leq s\leq D^2,\qquad|z_1-2s|=v_1-t\leq D.
        \end{align*}
		Thus \eqref{eq:drift} gives $\e^{z_1}k_{1,s}(z)\gtrsim_nD^{-n}$. For the original heat kernel this amounts to taking time $\lambda^2 s$.

		For $R$ we have $2D^2\leq z_1\le4D^2$. The first component in \eqref{eq:Rlimit} is negative. On the interval $|s-z_1/2|\leq D/2$, we have

$$
s\asymp D^2,\qquad
|z_1-2s|\leq D,\qquad
|z'|\leq\sqrt{n-1}\,D.
$$
Multiplying the first component by $-\e^{z_1}$ makes the integrand positive. Keeping only the contribution from this interval yields
		\begin{align*}
            c_nz_1\int_0^\infty s^{-\frac{n+3}2}\e^{-\frac{(z_1-2s)^2+|z'|^2}{4s}}\dd s\gtrsim_nD^2D^{-n-3}D=D^{-n}.
        \end{align*}

		For fixed $D$ and $h$, the pairs $(u,v)$ with $u\in F_t$, $v\in E_t$
		for some $0\leq t\leq h$ form a compact set disjoint from the diagonal.
		Since $\e^{z_1}\leq\e^{4D^2}$, the convergence in Lemma~\ref{lem:limit}
		remains uniform after multiplication by $\e^{z_1}$, with
		$s\in[D^2/2,D^2]$ in the case of $H^*$.
		For $|x|$ sufficiently large, the rescaled kernels therefore satisfy
		the same lower bounds with half the constants, uniformly in $U$.
		In the Riesz case we project onto $-Ue_1$.
		Integrating against $f\geq0$ and using $\e^{-z_1}=\e^{-u_1}\e^{v_1}$
		gives \eqref{eq:box}.
	\end{proof}

	\begin{proof}[Proof of Proposition~\ref{prop:step}]
	Let $D\ge4$ be the least integer such that
	\begin{align}\label{eq:D}
        \kappa_nD^{-n}|E|^{\frac1{p'}}|F|^{\frac1p}\geq \e N.
    \end{align}
	The minimality of the chosen integer and the last column of the table give the stated bounds on $D^2$. Now fix $h\ge1$ and let $|y-x|=h\rho(x)$. Set $\lambda=\rho(x)$ and choose an orthogonal matrix $U$ with $Ue_1=(y-x)/|y-x|$. Then $X(u)=x+\lambda Uu$ satisfies $X(he_1)=y$.
    
	To absorb the exponential factors in \eqref{eq:box}, set
	\begin{align*}
        V(u)=\e^{-pu_1}w(X(u)).
    \end{align*}
	We may take $|x|$ so large that Lemma~\ref{lem:box} applies and $1/2\leq\rho(y)/\lambda\le2$, since $|\lambda/\rho(y)-1|\leq h\lambda^2$.

	For $0\leq t\leq h$ take $f(v)=\e^{-v_1}\mathbf1_{E_t}(v)$. Then $|f|^pW=V\mathbf1_{E_t}$ and $\int_{E_t}\e^{v_1}f(v)\,\dd v=|E|$. By \eqref{eq:box} and \eqref{eq:scaled},
	\begin{align*}
        \kappa_nD^{-n}|E|\left(\int_{F_t}V\right)^{\frac1p}\leq N\left(\int_{E_t}V\right)^{\frac1p}.
    \end{align*}
	Rewriting this inequality in terms of averages and using \eqref{eq:D} gives
	\begin{align}\label{eq:gain}
        \avg V{F_t}^{\frac1p}\leq\frac N{\kappa_nD^{-n}|E|^{\frac1{p'}}|F|^{\frac1p}}\avg V{E_t}^{\frac1p}\leq\e^{-1}\avg V{E_t}^{\frac1p}.
    \end{align}
	For $R$ we have $F_t=E_{t+3D^2}$. For $H^*$, up to boundaries,
	\begin{align*}
        F_t=\bigcup_{\ell=0}^{D-1}E_{t+D^2+\ell D}
    \end{align*}
	is a disjoint union of $D$ translates of $E$. Since they have equal volume, at least one has average at most $\avg V{F_t}$. In either case, \eqref{eq:gain} gives a shift $s\in[D^2,3D^2]$ such that
	\begin{align}\label{eq:move}
        \avg V{E_{t+s}}^{\frac1p}\leq\e^{-1}\avg V{E_t}^{\frac1p}.
    \end{align}

	Set $t_0=0$. Whenever $t_j<h$, choose $s_j$ as follows.
	For $R$ take $s_j=3D^2$. For $H^*$ choose an index $\ell_j\in\{0,\ldots,D-1\}$
	for which the average of $V$ over $E_{t_j+D^2+\ell_jD}$ is minimal
	among the $D$ translates forming $F_{t_j}$, and set $s_j=D^2+\ell_jD$.
	In either case, put $t_{j+1}=t_j+s_j$. Then $D^2\leq s_j\leq3D^2$
	and \eqref{eq:move} holds with $t=t_j$ and $s=s_j$.

	Take $k$ minimal with $t_k\geq h$. This is possible
	since $t_j\geq jD^2$. The inequalities $t_{k-1}<h$
	and $t_k\leq3kD^2$, together with repeated application of \eqref{eq:move}, give
	\begin{align}\label{eq:iter}
        h\leq t_k<h+3D^2,\qquad k\geq\frac h{3D^2},\qquad\avg V{E_{t_k}}^{\frac1p}\leq\e^{-k}\avg V{E_0}^{\frac1p}.
    \end{align}
	It suffices to compare the initial and final boxes with balls. The bounds $0\leq t_k-h<3D^2$ and $1/2\leq\rho(y)/\lambda\leq2$ give, for $(t,z)=(0,x)$ and $(t_k,y)$,
	\begin{align*}
        X(E_t)\subset B(z,10\sqrt n\,D^2\rho(z)),\qquad|X(E_t)|=\lambda^n|E|\gtrsim_n|B_z|.
    \end{align*}
	The first comparison below follows from $t\leq u_1\leq t+D^2$ on $E_t$, the second from \eqref{eq:near}.
	\begin{align*}
        \avg V{E_t}^{\frac1p}\asymp_D\e^{-t}\avg w{X(E_t)}^{\frac1p}\asymp_D\e^{m(z)-t}.
    \end{align*}
	As the implicit constants are independent of $h$, there is a constant $A_D\ge1$ such that \eqref{eq:iter} yields
	\begin{align*}
        \e^{m(y)-t_k}\leq A_D\e^{-k}\e^{m(x)},\qquad m(y)-m(x)\leq h-\frac h{3D^2}+3D^2+\log A_D.
    \end{align*}
	This proves \eqref{eq:improvement} with $C_D=3D^2+\log A_D$.
\end{proof}

	\begin{proof}[Proof of Theorem~\ref{thm:nec}]
		With $D$ fixed, choose $h\geq1$ so large that $C_D\leq h/(6D^2)$.
		By Proposition~\ref{prop:step}, for all sufficiently large $|x|$
		and every $y$ satisfying $|y-x|=h\rho(x)$, we have
		\begin{align*}
        m(y)-m(x)\leq\left(1-\frac1{6D^2}\right)h.
		\end{align*}
        Thus \eqref{eq:step} holds with $a_0=1-1/(6D^2)$. Since \eqref{eq:loc} holds, Lemma~\ref{lem:step} with $a=1-1/(12D^2)$ gives \eqref{eq:balls} with
		\begin{align*}
            c=2p\left(1-\frac1{12D^2}\right)<2p.
        \end{align*}
		Write $D^2\leq C_n(1+N_R^2)$ in the Riesz case and
		$D^2\leq C_{n,p}(1+N_H^{2p})$ in the maximal case, with $C_n,C_{n,p}\geq1$,
		as in Proposition~\ref{prop:step}. Since increasing $c$ preserves \eqref{eq:balls},
		we may take $\delta_n=1/(12C_n)$ and $\delta_{n,p}=1/(12C_{n,p})$, respectively.
    \end{proof}

	\section{Proof of Theorem~\ref{thm:main} and its corollaries}\label{sec:proof}

	\begin{proof}[Proof of Theorem~\ref{thm:main}]
		Theorem~\ref{thm:nec} shows that either \eqref{eq:riesz} or \eqref{eq:max} implies \eqref{eq:balls}. Since $\e^{cr(|x|+r)}\leq\e^c\e^{cr|x|}$ for $0<r\le1$, we obtain \eqref{eq:unit}. Theorem~\ref{thm:suff} now gives both \eqref{eq:riesz} and \eqref{eq:max}.
	\end{proof}

	\begin{proof}[Proof of Corollary~\ref{cor:gauss}]
		 For $y,z\in B(x,r)$ we have
    \begin{align*}
        \big||y|^2-|z|^2\big|\leq |y-z|(|y|+|z|)\leq 4r(|x|+r).
    \end{align*}
    Consequently,
    \begin{align*}
        \avg{w_s}{B(x,r)}\avg{w_s^{1-p'}}{B(x,r)}^{p-1}\leq \e^{4|s|r(|x|+r)}.
    \end{align*}
    If $|s|<p/2$, then $4|s|<2p$, so \eqref{eq:balls} holds and Theorem~\ref{thm:main} gives both \eqref{eq:riesz} and \eqref{eq:max}.

    Conversely, suppose that either \eqref{eq:riesz} or \eqref{eq:max} holds. By Theorem~\ref{thm:main}, \eqref{eq:unit} holds for some $c<2p$. We show that necessarily $c\geq 4|s|$.

    For $T>2$ and $0<\eta<1/2$, set
    \begin{align*}
        B=B(Te_1,1),\qquad B_\pm=B\big((T\pm(1-\eta))e_1,\eta\big)\subset B.
    \end{align*}
    For $y\in B_+$ and $z\in B_-$ we have
    \begin{align*}
        |y|^2-|z|^2&\geq (T+1-2\eta)^2-(T-1+2\eta)^2\\
        &=4(1-2\eta)T.
    \end{align*}
    If $s\geq0$, we restrict the integrals of $w_s$ and $w_s^{1-p'}$ over $B$ to $B_+$ and $B_-$, respectively. If $s<0$, we interchange the two balls. Since $|B_\pm|=\eta^n|B|$, we obtain in either case
    \begin{align*}
        \eta^{np}\e^{4|s|(1-2\eta)T}\leq \avg{w_s}B\avg{w_s^{1-p'}}B^{p-1}\lesssim \e^{cT},
    \end{align*}
    where the last inequality follows from \eqref{eq:unit}. Taking logarithms, dividing by $T$ and letting $T\to\infty$  with $\eta$ fixed, we obtain $4|s|(1-2\eta)\leq c$. Letting $\eta\to0^+$ gives $4|s|\leq c<2p$, hence $|s|<p/2$.

    Finally, for $s=\pm p/2$ we have
    \begin{align*}
        \avg{w_s}{B(x,r)}\avg{w_s^{1-p'}}{B(x,r)}^{p-1}\leq \e^{2pr(|x|+r)}.
    \end{align*}
    This is \eqref{eq:balls} with $c=2p$. On using $\e^{2pr(|x|+r)}\leq \e^{2p}\e^{2pr|x|}$ for $0<r\leq1$, we get \eqref{eq:unit} with $c=2p$ as well. The preceding lower bound shows that every admissible $c$ in \eqref{eq:unit} satisfies $c\geq 4|s|=2p$. Theorem~\ref{thm:main} therefore rules out both \eqref{eq:riesz} and \eqref{eq:max}.
	\end{proof}

	\begin{proof}[Proof of Corollary~\ref{thm:heat}]
				We first prove \eqref{thm:heat(i)}. Suppose that \eqref{eq:unit} holds.
		As $r|x|\leq1$ whenever $r\leq\rho(x)$, this implies \eqref{eq:loc}.
		By Lemma~\ref{lem:step} we can write $w=v\e^{p\varphi}$ as in \eqref{eq:factor}.
		Choose $a<\theta<1$. Lemma~\ref{lem:bridge} now applies with
		$b_1=p\theta$ and $b_2=p'\theta$, proving \eqref{eq:twoscale}.
		For the reverse implication, the same choices in \eqref{eq:heatball} give \eqref{eq:balls}
		with $c=2p\theta<2p$. For $p=2$ the two parameters coincide, both being $2\theta$
		in $(0,2)$.

		For part~\eqref{thm:heat(ii)}, assume again that \eqref{eq:unit} holds.
		With the factorization \eqref{eq:factor}, choose
		\begin{align*}
            \frac1p<\beta<\min\left\{1,\frac1{p-1},\frac1{pa}\right\}.
        \end{align*}
		By the first two upper bounds and Jensen's inequality,
		\begin{align*}
            \avg{v^\beta}B\avg{v^{-\beta}}B\leq\avg vB^{\beta}\avg{v^{1-p'}}B^{(p-1)\beta}\leq[v]_{A_p}^{\beta}.
        \end{align*}
		Thus $w^\beta=v^\beta\e^{2\psi}$, where $\psi=p\beta\varphi/2$ and $2|\psi(x)-\psi(y)|\leq p\beta a\,d(x,y)$. The third upper bound gives $p\beta a<1$. Lemma~\ref{lem:bridge} with exponent $2$ and $b_1=b_2=1$ now gives $w^\beta\in A_{2,L}$.

		Conversely, suppose \eqref{eq:loc} holds and $w^\beta\in A_{2,L}$ for some $\beta>1/p$. By \eqref{eq:heatball} with exponent $2$,
		\begin{align*}
            \avg{w^\beta}{B(z,r)}\avg{w^{-\beta}}{B(z,r)}\lesssim\e^{2r(|z|+r)}.
        \end{align*}
			Fix $h\ge1$. For all sufficiently large $|x|$ and every $y$ with $|x-y|=h\rho(x)$,
		take $B=B(z,r)$ as in \eqref{eq:mid}. Then $2r(|z|+r)\leq h+4$ and Jensen's inequality gives
		\begin{align*}
            \e^{p\beta(m(y)-m(x))}&\leq\avg{w^\beta}{B_y}\avg{w^{-\beta}}{B_x}\\
			&\lesssim h^{2n}\avg{w^\beta}B\avg{w^{-\beta}}B\lesssim h^{2n}\e^h.
        \end{align*}
		Since $p\beta>1$, we can fix $h$ so large that
		\begin{align*}
            \frac{m(y)-m(x)}h\leq\frac1{p\beta}\left(1+\frac{2n\log h+C}h\right)<1.
        \end{align*}
			This gives \eqref{eq:step}, so Lemma~\ref{lem:step} yields \eqref{eq:unit}.
	\end{proof}

	As noted in the introduction, $w\in A_{p,L}$ implies both \eqref{eq:riesz}
	and \eqref{eq:max}. Neither estimate implies $w\in A_{p,L}$.
	Indeed, for $1/2<s<p/2$, both estimates hold for $w_s$ by Corollary~\ref{cor:gauss},
	whereas $w_s\notin A_{p,L}$ by Proposition~\ref{prop:gaussheat}.

    When $p=2$, Corollary~\ref{thm:heat} characterizes both estimates by the condition
    $w\in A_{2,L_b}$ for some $0<b<2$. For $p\ne2$, neither estimate is equivalent to $w\in\bigcup_{0<b<b_*}A_{p,L_b}$
    for any fixed $0<b_*<\infty$. Indeed, let $k=p-1$.
    By Proposition~\ref{prop:gaussheat},
    \begin{align*}
        w_s\in\bigcup_{0<b<b_*}A_{p,L_b}\ \Longleftrightarrow\ -\frac{b_*}{2}\min\{k,\sqrt k\}<s<\frac{b_*}{2}\min\{1,\sqrt k\}.
    \end{align*}
    Since $k\ne1$, the interval on the right is not symmetric about the origin and hence cannot coincide with the interval $(-p/2,p/2)$ in Corollary~\ref{cor:gauss}.

	We conclude by showing that the restrictions in Corollary \ref{thm:heat} are essential. The identity $H_t^{(b)}w_{\pm b/2}=\e^{\pm nt}w_{\pm b/2}$ gives
	\begin{align*}
    (H_t^{(p)}w_{\pm\frac p2})^{\frac1p}(H_t^{(p')}w_{\mp\frac{p'}2})^{\frac1{p'}}=\e^{\pm nt(\frac2p-1)}.
    \end{align*}
	Choose the sign so that the exponent is nonpositive. With this sign, \eqref{eq:twoscale} holds at $\theta=1$, although both operator bounds fail. For the second assertion we may use either sign. Indeed, $w_{\pm p/2}$ satisfy \eqref{eq:loc}, and $w_{\pm p/2}^{1/p}=w_{\pm1/2}$. Also,
    $$
    (H_tw_{1/2})(H_tw_{-1/2})=1.
    $$
    Hence $w_{\pm p/2}^{1/p}\in A_{2,L}$. This shows why $\beta=1/p$ must be excluded in part (ii).

	Finally, to see that \eqref{eq:loc} cannot be omitted, take $w(x)=|x|^{n(p-1)}$ and $1/p<\beta<1/(p-1)$. Since $0<n(p-1)\beta<n$, we have $w^\beta\in A_2$. Indeed, for $|\alpha|<n$,
	\begin{align*}
    \avg{|\,\cdot\,|^\alpha}{B(x,r)}\asymp_\alpha(|x|+r)^\alpha.
    \end{align*}
	For $|x|>2r$, use $|y|\asymp|x|$ on $B(x,r)$. For $|x|\le2r$, polar coordinates on $B(0,3r)$ give the upper bound, and integration over $B(x,r)\setminus B(0,r/2)$ gives the lower bound. Lemma~\ref{lem:bridge} with $\varphi=0$ yields $w^\beta\in A_{2,L}$. Since $\sigma(x)=|x|^{-n}$ is not integrable near the origin, \eqref{eq:loc} fails.

\section{Comparison of the weight classes}\label{sec:comparison}
     For $1<p<\infty$, let $\mathcal W_p$ denote the class of weights $w$ for
which $R$ is bounded on $L^p(w)$. By Theorem~\ref{thm:main}, this is also
the class of weights for which $H^*$ is bounded on $L^p(w)$. We have
\begin{align*}
    A_p\subsetneq A_{p,L}\subsetneq\mathcal W_p.
\end{align*}
Indeed, if $w\in A_p$, then \eqref{eq:factor} holds with $v=w$,
$\varphi=0$ and any $0<a<\min\{1/p,1/p'\}$. Lemma~\ref{lem:bridge}
with $b_1=b_2=1$ now gives $w\in A_{p,L}$.
For $w\in A_{p,L}$, raising \eqref{eq:heatball} with $b_1=b_2=1$
to the $p$th power gives \eqref{eq:balls} with $c=p<2p$.
Hence $w\in\mathcal W_p$ by Theorem~\ref{thm:main}.
As shown in Section~\ref{sec:proof}, the second inclusion is strict
since $w_s\in\mathcal W_p\setminus A_{p,L}$ whenever $1/2<s<p/2$.

	To prove that the first inclusion is strict, we show that $w_s\in A_p$
if and only if $s=0$. Clearly $w_0=1\in A_p$. For $s\ne0$ and $T>2$, take
\begin{align*}
    B_\pm=B\big((T\pm\frac34)e_1,\frac14\big)\subset B=B(Te_1,1).
\end{align*}
We have $|y|\geq T+1/2$ on $B_+$ and $|y|\leq T-1/2$ on $B_-$.
For $s>0$, integrate $w_s$ on $B_+$ and $w_s^{1-p'}$ on $B_-$.
For $s<0$, interchange the two balls. In either case,
\begin{align*}
    \avg{w_s}B\avg{w_s^{1-p'}}B^{p-1}
    &\geq 4^{-np}\e^{|s|((T+\frac12)^2-(T-\frac12)^2)}
     =4^{-np}\e^{2|s|T}.
\end{align*}
Letting $T\to\infty$ shows that \eqref{eq:Ap} fails even if the supremum
is restricted to balls of radius one. Thus, by Proposition~\ref{prop:gaussheat}
with $b=1$,
\begin{align*}
    w_s\in A_{p,L}\setminus A_p
    \qquad\text{for } 0<s\leq\frac12\min\{1,\sqrt{p-1}\}.
\end{align*}

Finally, since $1/4<p/2$ for every $1<p<\infty$, Corollary~\ref{cor:gauss}
and the preceding calculation give $w_{1/4}\in\mathcal W_p\setminus A_p$
for all such $p$. Thus, for the fixed weight $w_{1/4}(x)=\e^{|x|^2/4}$,
$R$ and $H^*$ are bounded
on $L^p(w_{1/4})$, while neither $\nabla(-\Delta)^{-1/2}$ nor $M$
is bounded on $L^p(w_{1/4})$.

	\subsection*{Declaration of AI usage}

	During the preparation of this manuscript, the authors used GPT-6.3 Astra to assist with computations and language editing. The authors take responsibility for the mathematical arguments and the final content of the paper.

	\subsection*{Acknowledgments}

	The authors would like to thank Lixin Yan for helpful discussions. Y. Wang was supported by the China Postdoctoral Science Foundation (No. 2026M804234).

\end{document}